\documentclass[11pt,a4paper]{article}
\usepackage[T1]{fontenc}
\usepackage[utf8]{inputenc}
\usepackage{lmodern,amsmath,amssymb,amsthm,mathtools}
\usepackage[margin=27mm]{geometry}
\usepackage{microtype,booktabs,array,enumitem,tikz,needspace}
\usetikzlibrary{arrows.meta,positioning}
\usepackage[colorlinks=true,linkcolor=blue!45!black,citecolor=blue!45!black,urlcolor=blue!45!black]{hyperref}
\usepackage[nameinlink,noabbrev]{cleveref}
\hypersetup{pdftitle={A shortest-path criterion for isomorphic resonance graphs},pdfauthor={Guangfu Wang},pdfkeywords={resonance graph, plane bipartite graph, perfect matching, distributive lattice, graph isomorphism}}
\newtheorem{theorem}{Theorem}[section]
\newtheorem{lemma}[theorem]{Lemma}
\newtheorem{proposition}[theorem]{Proposition}
\newtheorem{corollary}[theorem]{Corollary}
\theoremstyle{definition}
\newtheorem{example}[theorem]{Example}
\theoremstyle{remark}

\newcommand{\J}{\mathcal J}
\newcommand{\F}{\mathcal F}
\newcommand{\T}{\mathcal T}
\newcommand{\B}{\mathcal B}
\newcommand{\op}{\mathrm{op}}
\newcommand{\Z}{\mathbb Z}
\newcommand{\one}{\mathbf1}
\newcommand{\Sig}{\mathfrak S}
\DeclareMathOperator{\Cov}{Cov}
\DeclareMathOperator{\dist}{dist}
\DeclareMathOperator{\diam}{diam}
\DeclareMathOperator{\idim}{idim}
\setlist[enumerate]{itemsep=3pt,topsep=5pt}
\tikzset{vertex/.style={circle,fill=black,inner sep=1.7pt},every picture/.style={line width=.65pt}}

\title{A shortest-path criterion for isomorphic resonance graphs}
\author{Guangfu Wang\textsuperscript{a},Saihua Liu\textsuperscript{b}\footnote{Corresponding author.}\\[4pt]
\small\textsuperscript{a}School of Mathematics and Information Sciences, Yantai University,\\[-1pt]
\small Yantai, Shandong Province 264005, China\\[3pt]
\small\textsuperscript{b}School of Mathematics and Computational Science, Wuyi University,\\[-1pt]
\small Jiangmen, Guangdong Province 529020, China\\[3pt]
\small\texttt{gfwang@ytu.edu.cn, j001716@wyu.edu.cn}}
\date{}

\begin{document}
\maketitle
\begin{abstract}
We characterize when two connected plane bipartite graphs have isomorphic resonance graphs by an invariant constructed from one perfect matching and directed shortest paths. The construction records face-height thresholds and their implications. For an elementary graph, the resulting poset is a shortest-path presentation of the classical potential poset; the resonance graph determines it up to order duality. For a general connected graph, we identify the threshold coordinates that cannot change under a facial flip. Each ideal of their induced subposet determines an explicit residual poset, whose ideal graph is one resonance component. The multiset of residual-poset types, taken up to componentwise duality, is a complete invariant, including component multiplicities and isolated perfect matchings. The construction has a polynomial-size threshold set, although its list of resonance components may be exponential. We specify the relation to existing matching-lattice and orientation-flip results and give examples and reproducible finite checks.
\end{abstract}

\section{Introduction}

The resonance graph $R(G)$ of a plane bipartite graph $G$ has its perfect matchings as vertices. Two matchings are adjacent when their symmetric difference is the entire boundary of one finite face and that boundary is a simple cycle. Perfect matchings represent Kekul\'e structures in chemical graph theory, and resonance graphs encode their local interactions. Their structure connects matching theory with distributive lattices, median graphs and hypercube embeddings. An inverse question asks which embedded graphs give the same resonance graph.

Brezovnik et al.~\cite{Brezovnik2024} characterized pairs of $2$-connected outerplane bipartite graphs with isomorphic resonance graphs. Their descriptions include reducible face decompositions and order ideals of face posets. They then posed Problem~2: characterize plane (elementary) bipartite graphs with isomorphic resonance graphs. Related work treats the daisy-cube case~\cite{Brezovnik2026,CheTratnik2026}. The underlying lattice theory is classical. Lam and Zhang~\cite{LamZhang2003} established matching-lattice representations, and Zhang et al.~\cite{ZhangLamShiu2008} developed face-height labellings and binary codings. Shortest-path constraints on heights appear explicitly in Kenyon et al.~\cite[Section~4.2.1]{KOS2006}. Knauer~\cite[Theorems~3.6, 3.8 and 3.10]{Knauer2008} constructed potential posets and studied which directed graphs generate the same orientation-flip lattice.

Two features must be retained when applying this theory beyond the outerplane case. First, a finite face can contribute several threshold levels, so one poset element per face is insufficient. Second, for a non-elementary graph, a cover in the lattice of all feasible heights need not be a permitted facial flip. Lattice decompositions of the resonance components are already known~\cite{Fournier2003,Zhang2010}. To compare the resulting unlabelled resonance graphs, one needs an explicit description of each component type and its multiplicity from the embedded input.

We give such a description for the connected version of Problem~2. Throughout the main results, graphs are finite, simple and connected, and their plane embeddings, including the unbounded face, are fixed. Resonance adjacency has the entire-facial-boundary meaning specified above. Under these assumptions it agrees with the facial edge-set definition in~\cite{Brezovnik2024}, as explained in \cref{sec:general}. Graphs without perfect matchings have empty resonance graphs. A qualified extension to disconnected embeddings is discussed in \cref{sec:scope}.

Starting with any perfect matching, we assign weights zero and one to the two directions of each dual edge. Directed shortest paths give both the allowed height range of each face and every implication between height thresholds. We identify mutually implied thresholds and mark those that cannot change in a facial flip. Fixing the marked coordinates leaves an explicit residual poset. This construction uses the embedded input without first listing its perfect matchings.

The proof separates the height representation from the permitted moves. In \cref{sec:potentials} we derive the shortest-path formulas and their ideal representation. The finite covering-graph argument in \cref{sec:rigidity} specifies exactly how order duality enters. For elementary graphs, the irreducibility theorem of Zhang et al.~\cite[Theorem~3.6]{ZhangYangYao2014} reduces componentwise duality to a single global reversal. In \cref{sec:general}, an ideal-interval argument gives the residual posets for arbitrary connected graphs. The covering-graph input is a distributive-lattice specialization of classical results discussed by Jakub\'ik~\cite{Jakubik1985}.

The elementary criterion is thus an explicit application of established potential-poset and matching-lattice theory; \cref{prop:knauer} identifies the potential poset precisely. The contribution of the general formulation is the facially marked threshold construction, the residual formula \eqref{eq:residual}, and their assembly into one complete invariant that retains component multiplicities. The interval argument applies to any poset with designated forbidden labels; its role here is to combine the matching data with the original facial boundaries. We do not claim the underlying potential representation, lattice-component existence or irreducibility theorem as new. The threshold set has polynomial size, but the component list can be exponential, and the criterion still requires finite poset isomorphism comparisons.

\subsection{The elementary criterion}
Let $o$ be the unbounded face and let $\F$ be the set of finite faces of a plane bipartite graph $G$. Choose a black--white colouring and a perfect matching $M_0$. Orient every edge from black to white. For an oriented edge $e$, let $L_e$ and $R_e$ be the faces on its left and right, and put $m_e=\one_{\{e\in M_0\}}$. Construct a weighted directed dual $D=D(G,M_0)$ by assigning
\begin{equation}\label{eq:dual}
 L_e\longrightarrow R_e\text{ weight }m_e,
 \qquad R_e\longrightarrow L_e\text{ weight }1-m_e.
\end{equation}
Parallel arcs are allowed, and the weight is a function $c:A(D)\to\{0,1\}$ on individual arcs. A bridge gives dual loops, which impose no additional restriction. Let $d(f,g)$ denote the directed shortest-path distance in $D$, and set
\begin{equation}\label{eq:bounds}
 \ell_f=-d(f,o),\qquad u_f=d(o,f).
\end{equation}
The \emph{threshold set} and its relation are
\begin{align}
 \T_G&=\{(f,k):f\in\F,\ \ell_f<k\le u_f,\ k\in\Z\},\label{eq:thresholds}\\
 (f,k)\preceq(g,t)&\quad\Longleftrightarrow\quad k\le t-d(f,g).\label{eq:order}
\end{align}
An elementary bipartite graph is a connected bipartite graph that has a perfect matching and in which every edge belongs to a perfect matching. For such a graph, \cref{lem:elementary} proves that \eqref{eq:order} is a partial order; we write $P_G$ for this poset. Put $P_{K_2}=\varnothing$. The order dual of a poset $P$ is denoted by $P^{\op}$.

\begin{theorem}\label{thm:main}
For plane elementary bipartite graphs $G$ and $H$,
\[
 R(G)\cong R(H)
 \quad\Longleftrightarrow\quad
 P_G\cong P_H\ \text{ or }\ P_G\cong P_H^{\op}.
\]
If $G$ has $q$ finite faces, then $|P_G|\le\lceil q(q+2)/4\rceil$. The poset $P_G$ is computable from one perfect matching and directed shortest paths, and its isomorphism class up to duality is independent of the choices in the construction.
\end{theorem}

The numerical bound in \cref{thm:main} follows from Zhang's known sharp diameter bound~\cite{Zhang2010}, since $|P_G|=\diam R(G)$; it is not a new extremal estimate. For arbitrary connected graphs, \cref{prop:size} gives the separate bound $|\T_G|\le q(q+1)/2$ before taking the threshold quotient.

The poset isomorphisms in \cref{thm:main} are unlabelled. They need not preserve the sets of thresholds belonging to the same original face. The general criterion is stated in \cref{thm:general}, after the elements that cannot be flipped have been defined.

\section{Face potentials and threshold ideals}\label{sec:potentials}

For a finite poset $P$, an \emph{order ideal} is a subset $I$ such that $x\in I$ and $y\le x$ imply $y\in I$. Let $\J(P)$ be the set of its order ideals, ordered by inclusion. It is a distributive lattice. Write $\Cov\J(P)$ for its undirected covering graph. Its edges join ideals that differ by exactly one element. The empty poset has one ideal, and $\Cov\J(\varnothing)=K_1$.

We retain the notation of \eqref{eq:dual}--\eqref{eq:order}. Throughout this section, $G$ is a connected plane bipartite graph admitting a perfect matching; it need not be elementary.

\begin{lemma}\label{lem:heights}
Perfect matchings of $G$ correspond bijectively to integer vectors $h=(h_f)_{f\in\F\cup\{o\}}$ satisfying
\begin{equation}\label{eq:constraints}
 h_o=0,\qquad h_v-h_u\le c(a)
 \quad\text{for every arc }a:u\to v\text{ of }D.
\end{equation}
The corresponding matching has edge indicators
\begin{equation}\label{eq:matching}
 x_e=m_e+h_{L_e}-h_{R_e}.
\end{equation}
\end{lemma}

\begin{proof}
Orient the primal edges from black to white. For perfect matchings $M$ and $M_0$, the difference of their indicator vectors is an integer circulation: its signed sum at each vertex is zero. More explicitly, $M\triangle M_0$ is a union of vertex-disjoint alternating cycles $C_1,\ldots,C_s$. On each cycle the difference is one of its two oriented unit circulations. Choose $\varepsilon_i\in\{-1,1\}$ so that this circulation equals the signed boundary of the interior of $C_i$, in the convention of \eqref{eq:matching}, and set
\[
 h_f=\sum_{i=1}^s\varepsilon_i\,
 \one_{\{f\text{ lies inside }C_i\}},\qquad h_o=0.
\]
Crossing an edge of $C_i$ changes this potential by the required unit; across every other edge its contribution is zero. Summing over the cycles gives \eqref{eq:matching}. This proves existence and integrality, including when the cycles are nested. A bridge has the same face on both sides and contributes zero.

The inequalities $0\le x_e\le1$ in \eqref{eq:matching} are exactly
\[
 h_{R_e}-h_{L_e}\le m_e,
 \qquad h_{L_e}-h_{R_e}\le1-m_e,
\]
which are \eqref{eq:constraints}. Conversely, an integer solution gives $x_e\in\{0,1\}$ on every edge. The difference $x-m$ is a circulation: around each vertex the successive face-potential differences telescope to zero. Since all incident primal edges point outward at a black vertex and inward at a white vertex, the sum of incident edge indicators remains one at every vertex. Hence $x$ is the indicator of a perfect matching. Uniqueness follows from the connectedness of the dual after loops are ignored.
\end{proof}

The circulation interpretation is the usual face-potential model behind planar matching and orientation-flip lattices; see~\cite{LamZhang2003,ZhangLamShiu2008,Knauer2008,Aichholzer2021}. The directed shortest-path formulation also appears in the dimer setting of Kenyon et al.~\cite[Section~4.2.1]{KOS2006}. We give the details to fix the signs in the shortest-path formula.

\begin{lemma}\label{lem:extrema}
The vectors $\ell$ and $u$ in \eqref{eq:bounds}, with $\ell_o=u_o=0$, are feasible in \eqref{eq:constraints}. Every feasible vector $h$ satisfies $\ell_f\le h_f\le u_f$ for all faces $f$.
\end{lemma}

\begin{proof}
Summing the inequalities along an $o$--$f$ path gives $h_f\le d(o,f)$, and summing along an $f$--$o$ path gives $h_f\ge-d(f,o)$. For an arc $a\to b$ of cost $c$, the triangle inequalities
\[
 d(o,b)\le d(o,a)+c,\qquad d(a,o)\le c+d(b,o)
\]
show that both $u_b-u_a\le c$ and $\ell_b-\ell_a\le c$. The underlying dual is connected, and each edge can be traversed in both directions. Hence all distances are finite nonnegative integers, and $d(o,o)=0$.
\end{proof}

An event $(f,k)\in\T_G$ records the inequality $h_f\ge k$. Each event occurs for some feasible height vector and fails for another, by \cref{lem:extrema}.

\begin{lemma}\label{lem:implication}
For events $(f,k),(g,t)\in\T_G$, relation \eqref{eq:order} holds if and only if every feasible height vector with $h_g\ge t$ also has $h_f\ge k$.
\end{lemma}

\begin{proof}
Every feasible vector satisfies $h_g-h_f\le d(f,g)$, proving one implication. For the converse define, for all faces $x$,
\begin{equation}\label{eq:witness}
 H_x=\max\{\ell_x,\ t-d(x,g)\}.
\end{equation}
The vector $x\mapsto t-d(x,g)$ satisfies each difference inequality by the triangle inequality. The coordinatewise maximum of two solutions $p,q$ is again a solution, since
\[
 \max\{p_b,q_b\}\le\max\{p_a+c,q_a+c\}
 =\max\{p_a,q_a\}+c.
\] Moreover $H_o=0$, since $t\le u_g=d(o,g)$, and $H_g=t$, since $t>\ell_g$. Thus $H$ is feasible. If $k>t-d(f,g)$, then both terms defining $H_f$ are smaller than $k$, and $H$ disproves the implication.
\end{proof}

Relation \eqref{eq:order} is reflexive and transitive by the triangle inequality. Define
\[
 a\sim b\quad\Longleftrightarrow\quad a\preceq b\text{ and }b\preceq a,
\]
and let $P_G=\T_G/{\sim}$ carry the quotient order. For a height vector $h$, define
\begin{equation}\label{eq:idealmap}
 I(h)=\{[(f,k)]\in P_G:k\le h_f\}.
\end{equation}
Membership is well defined by \cref{lem:implication}. Distinct thresholds on one face are never identified: $(f,k)\sim(f,t)$ implies $k=t$ because $d(f,f)=0$. When $I\subseteq P_G$, write $\widetilde I$ for the union of its threshold classes in $\T_G$.

\begin{proposition}\label{prop:ideals}
The map $h\mapsto I(h)$ is a bijection from the feasible height vectors to $\J(P_G)$. Its inverse is
\begin{equation}\label{eq:inverse}
 h_f=\ell_f+|\{k:(f,k)\in\widetilde I\}|,
 \qquad h_o=0.
\end{equation}
\end{proposition}

\begin{proof}
By \cref{lem:implication}, $I(h)$ is an ideal. On any fixed face, the events form a chain in their increasing threshold order, so \eqref{eq:inverse} recovers $h$.

Conversely, let $I$ be an ideal. Its lift contains a prefix of every face chain, and \eqref{eq:inverse} therefore gives an integer vector with $\ell\le h\le u$. Consider an arc $a\to b$ of weight $c$ between finite faces. Suppose $h_b>h_a+c$. Then $h_b>\ell_b$, because $\ell_b\le\ell_a+c\le h_a+c$. Also
\[
 \ell_a<h_b-c\le u_b-c\le u_a.
\]
Thus both $(b,h_b)$ and $(a,h_b-c)$ are events, with the former included and the latter excluded. But $d(a,b)\le c$, so \eqref{eq:order} puts $(a,h_b-c)$ below $(b,h_b)$, a contradiction. For an arc $\alpha:o\to b$, the bound $h_b\le u_b\le c(\alpha)$ applies. For an arc $\alpha:a\to o$, we have $h_a\ge\ell_a\ge-c(\alpha)$. Dual loops satisfy their inequalities automatically, since their weights are nonnegative. Hence $h$ is feasible and $I=I(h)$.
\end{proof}

\begin{proposition}\label{prop:size}
If $G$ has $q$ finite faces, then
\begin{equation}\label{eq:size}
 |P_G|\le|\T_G|
 =\sum_{f\in\F}\bigl(d(o,f)+d(f,o)\bigr)
 \le\frac{q(q+1)}2.
\end{equation}
\end{proposition}

\begin{proof}
Let $\delta_f$ be the ordinary distance from $o$ to $f$ in the underlying dual graph. Traverse a shortest ordinary path in both directions. The two arc costs contributed by each of its edges sum to one, whence $d(o,f)+d(f,o)\le\delta_f$. List the finite faces by nondecreasing ordinary distance, with distances $\delta_1,\ldots,\delta_q$. A shortest path to the $i$th face contains a face at every smaller distance, so $\delta_i\le i$. Summation gives \eqref{eq:size}. The assertion includes $q=0$.
\end{proof}

This bound controls the original threshold set for general connected graphs. In the elementary case every class is a singleton, and the stronger known bound stated in \cref{thm:main} applies.

\section{Undirected ideal graphs}\label{sec:rigidity}

The \emph{comparability graph} of a poset joins distinct comparable elements. Its connected components inherit orders from the poset. Their disjoint union is the original poset, and its ideal lattice is the direct product of their ideal lattices.

We use the following finite distributive-lattice form of the classical covering-graph isomorphism theorem; see Jakub\'ik~\cite{Jakubik1985}. The short proof identifies exactly the information needed later.

\begin{lemma}\label{lem:rigidity}
For finite posets $P$ and $Q$, the graphs $\Cov\J(P)$ and $\Cov\J(Q)$ are isomorphic if and only if their comparability components can be paired so that each pair consists of isomorphic or dual posets.
\end{lemma}

\begin{proof}
For ideals $I,J$ of $P$,
\begin{equation}\label{eq:idealdistance}
 \dist(I,J)=|I\triangle J|.
\end{equation}
Every move changes one element, which gives the lower bound. If $x$ is maximal in $I\setminus J$, it is maximal in $I$: an element of $I$ strictly above it cannot lie in $I\setminus J$ by maximality, and cannot lie in $J$ by the ideal property of $J$. Thus such elements can be deleted until $I\cap J$ is reached. Next add the missing elements of $J$ in a linear extension of their induced order. Each predecessor is then already present, so every intermediate set is an ideal. The resulting path has length $|I\triangle J|$. Consequently the diameter is $|P|$.

Suppose $\varphi:\Cov\J(P)\to\Cov\J(Q)$ is an isomorphism. The images $A=\varphi(\varnothing)$ and $B=\varphi(P)$ satisfy $|A\triangle B|=|P|=|Q|$, so $B=Q\setminus A$. Both $A$ and its complement are ideals. There can therefore be no comparability between $A$ and $Q\setminus A$, and $A$ is a union of comparability components of $Q$.

Reverse the order on the components contained in $A$, and complement the ideal coordinates on those components. This gives a graph isomorphism from $\Cov\J(Q)$ to $\Cov\J(Q')$ sending $A$ to the empty ideal, where $Q'$ is obtained by those component reversals. The composite with $\varphi$ preserves the empty ideal. The ideal order is recovered from this root by
\begin{equation}\label{eq:rootorder}
 I\subseteq J\quad\Longleftrightarrow\quad
 \dist(\varnothing,J)=\dist(\varnothing,I)+\dist(I,J).
\end{equation}
It follows that $\J(P)\cong\J(Q')$ as lattices. Their join-irreducible elements are precisely the principal ideals, ordered as $P$ and $Q'$, respectively. Thus $P\cong Q'$, as required.

Conversely, an order isomorphism induces an isomorphism of ideal graphs. On a reversed component, taking complements gives the required isomorphism of the undirected ideal graphs. Applying these maps independently to the components proves sufficiency.
\end{proof}

For a comparability-connected poset $C$, let $[C]_{\pm}$ denote its isomorphism type with $C$ and $C^{\op}$ identified. Define
\begin{equation}\label{eq:sigma}
 \sigma(P)=\{\!\{[C]_{\pm}:C\text{ is a comparability component of }P\}\!\}.
\end{equation}
Double braces denote a multiset: repeated types retain their multiplicities. For the empty poset, $\sigma(\varnothing)$ is the empty multiset. Thus \cref{lem:rigidity} says that $\sigma(P)$ is a complete invariant of $\Cov\J(P)$.

\section{Elementary graphs}\label{sec:elementary}

\begin{lemma}\label{lem:elementary}
If $G\ne K_2$ is plane elementary bipartite, then every equivalence class of thresholds is a singleton. Every finite face has a simple cycle as its boundary, and
\begin{equation}\label{eq:elementaryrep}
 R(G)\cong\Cov\J(P_G).
\end{equation}
\end{lemma}

\begin{proof}
First, $G$ has no cut vertex. Indeed, suppose that deleting a vertex $v$ gives components $H_1,\ldots,H_r$, where $r\ge2$. In any perfect matching, $v$ is matched into exactly one component; that component has odd order and every other component has even order. Thus the unique odd component is fixed by $G-v$. Every edge from $v$ to an even component belongs to no perfect matching, contrary to elementaryness. Since $G\ne K_2$ has at least four vertices, it is $2$-connected. Its facial boundaries are therefore simple cycles. Orient unmatched edges from black to white and matched edges from white to black; call this orientation $\vec G_{M_0}$. Every unmatched edge belongs to the symmetric difference of $M_0$ with a perfect matching containing it, and hence to an $M_0$-alternating cycle. No edge of $M_0$ is fixed in every perfect matching: otherwise every other edge at either of its ends would be forbidden, which, by connectedness and elementaryness, would force $G=K_2$. Thus each matched edge also lies on an alternating cycle.

Each edge of $\vec G_{M_0}$ therefore lies on a directed cycle. If there were several strong components, connectedness would give an edge between two of them; such an edge cannot lie on a directed cycle. Hence $\vec G_{M_0}$ is strongly connected. The zero-weight arcs of $D$ form its left-to-right directed dual. A simple directed cycle in that dual is a Jordan curve crossing primal edges all in the same direction across the curve. These edges form a directed cut, contradicting strong connectivity. Every nontrivial closed directed walk contains a directed cycle, so the zero-weight dual is acyclic. This is the usual directed planar cycle--cut duality; see also~\cite{Aichholzer2021}.

If $(f,k)\sim(g,t)$, then
\[
 d(f,g)+d(g,f)\le0.
\]
Nonnegative weights force both distances to be zero and $k=t$. Distinct faces with mutual zero distance would produce a nontrivial closed zero-weight directed walk, and hence a directed zero-weight cycle. Hence $f=g$, and all classes are singletons.

By \cref{prop:ideals}, a covering pair of ideals differs in one threshold. The corresponding height vectors differ by one in precisely one finite-face coordinate. Formula~\eqref{eq:matching} shows that the two matchings differ exactly on that facial cycle. Conversely, the circulation of a facial cycle changes precisely that face height by one. Thus ideal-cover adjacency agrees with resonance adjacency, proving \eqref{eq:elementaryrep}.
\end{proof}

We recall the irreducibility theorem of Zhang et al.~\cite[Theorem~3.6]{ZhangYangYao2014}: the matching lattice of a plane elementary bipartite graph is directly indecomposable. Under \eqref{eq:matching}, an increasing facial height orients every facial flip by the same clockwise alternating convention (or its global reverse, depending on the colouring convention). Thus the height order is the classical matching order or its dual. Global reversal does not affect direct indecomposability. Under \eqref{eq:idealmap}, this implies that $P_G$ is comparability-connected whenever it is nonempty. Indeed, a partition into two nonempty comparability components would give a nontrivial direct-product decomposition of $\J(P_G)$.

\begin{proof}[Proof of \cref{thm:main}]
For $G,H\ne K_2$, combine \cref{lem:elementary} with \cref{lem:rigidity} and the preceding irreducibility theorem. Since each poset has only one comparability component, the permitted reversals are precisely no reversal or reversal of the whole poset. The graph $K_2$ has a unique perfect matching and empty threshold poset. Any other elementary graph has at least two perfect matchings, so its resonance graph is not $K_1$. This covers the exceptional case. By \cref{lem:elementary} and \eqref{eq:idealdistance}, $|P_G|=\diam R(G)$. Zhang's sharp diameter bound~\cite{Zhang2010} gives the numerical bound in the theorem. Independence of choices is proved in \cref{prop:choices}.
\end{proof}

The isometric dimension of a graph is the minimum dimension of a hypercube into which it embeds isometrically, when such an embedding exists.

\begin{corollary}\label{cor:diameter}
For a plane elementary bipartite graph,
\[
 \diam R(G)=\idim R(G)=|P_G|
 =\sum_{f\in\F}\bigl(d(o,f)+d(f,o)\bigr).
\]
\end{corollary}

\begin{proof}
The diameter equality follows from \eqref{eq:idealdistance}. The incidence vectors of ideals give an isometric embedding into the $|P_G|$-cube. Any isometric embedding needs at least the diameter many coordinates. For $K_1=R(K_2)$ both quantities are zero.
\end{proof}

This is a consequence of the standard ideal-lattice representation. Related isometric-dimension and matching-coding questions are studied in~\cite{Che2026}; the corollary is included to interpret the number of thresholds, not as a new hypercube representation theorem.

The following comparison identifies the objects used here with Knauer's potential-poset construction~\cite[Theorems~3.6 and~3.8]{Knauer2008}. It records the equivalence of the two representations.

\begin{proposition}\label{prop:knauer}
For an elementary graph $G\ne K_2$, translation by the minimum height vector identifies $P_G$ with Knauer's potential poset of the zero-weight dual orientation at the minimum matching. The identification preserves each face chain.
\end{proposition}

\begin{proof}
Let $G\ne K_2$ be elementary, let $M_-$ be the matching of height $\ell$, and write $D_-=D(G,M_-)$. Denote its distances by $d_-$. Replacing the reference matching by $M_-$ gives
\[
 d_-(f,g)=d(f,g)+\ell_f-\ell_g,
 \qquad d_-(f,o)=0,
 \qquad d_-(o,f)=u_f-\ell_f.
\]
Let $E_-$ be the digraph consisting of the zero-weight arcs of $D_-$, with duplicate arcs suppressed. It is acyclic by \cref{lem:elementary}, and every face has a directed path to $o$ because $d_-(f,o)=0$. Consequently $o$ is its unique sink. Put $z_f=h_f-\ell_f$. The height inequalities along $f\to g\in A(E_-)$ become
\[
 0\le z_f-z_g\le1,
 \qquad z_o=0.
\]
Knauer's potential $\pi(f)$ counts the minimum number of forward arcs on an $f$--$o$ path in $E_-$, allowing either direction of traversal. Reversing the path shows that
\[
 \pi(f)=d_-(o,f)=u_f-\ell_f.
\]
Hence the map from our thresholds to Knauer's potential elements is
\[
 (f,k)\longmapsto f_{\,k-\ell_f}.
\]
His Theorems~3.6 and~3.8 identify the ideals of the potential poset with the same feasible vectors $z$, using the subsets $\{f_i:1\le i\le z_f\}$. By \cref{prop:ideals}, the displayed map therefore identifies the two families of ideals. A finite poset is determined by its ideals, since $x\le y$ exactly when every ideal containing $y$ contains $x$. Thus this map is an order isomorphism, preserving the chains belonging to individual faces.
\end{proof}

\section{Frozen thresholds and all resonance components}\label{sec:general}

We now return to an arbitrary connected plane bipartite graph with a perfect matching. The periphery of each of its faces is connected, whereas a nonempty symmetric difference of perfect matchings is $2$-regular. Consequently such a symmetric difference can equal the edge set of a facial periphery only when that periphery is a single simple cycle. Thus the facial-cycle convention agrees with the edge-set definition in~\cite{Brezovnik2024} for all graphs considered in the main theorems.

Work with the quotient poset $P_G$ of \cref{sec:potentials}. An element of $P_G$ is \emph{flippable} if its threshold class is a singleton $\{(f,k)\}$ and the boundary of $f$ is a simple cycle. This is a property of the label, not a claim that it can be toggled at every ideal: a particular toggle must still give another ideal. Let $\B_G$ be the induced subposet of the remaining elements. We call their membership coordinates \emph{frozen}: this refers to their invariance within a resonance component, not necessarily across all perfect matchings.

\begin{lemma}\label{lem:allowed}
Under \eqref{eq:idealmap}, the resonance graph is obtained from $\Cov\J(P_G)$ by keeping exactly those edges that add or delete a flippable element.
\end{lemma}

\begin{proof}
A facial-cycle flip changes one face height by one, so it changes the truth value of precisely one threshold event. Its equivalence class must therefore be a singleton, and the corresponding element is flippable. The two ideals form a covering pair.

Conversely, suppose a covering pair of ideals differs in a flippable element $\{(f,k)\}$. Formula~\eqref{eq:inverse} shows that only $h_f$ changes, by one. Formula~\eqref{eq:matching} then shows that the matching symmetric difference is exactly the boundary cycle of $f$, so the pair is a resonance edge.
\end{proof}

For a subset $X$ of a poset $P$, use
\[
 \downarrow_P X=\{p:p\le x\text{ for some }x\in X\},\qquad
 \uparrow_P X=\{p:x\le p\text{ for some }x\in X\}.
\]
For $J\in\J(\B_G)$ define, with the induced orders,
\begin{equation}\label{eq:residual}
 A_J=\downarrow_{P_G}J,\qquad
 Z_J=\uparrow_{P_G}(\B_G\setminus J),\qquad
 Q_J=P_G\setminus(A_J\cup Z_J).
\end{equation}

\begin{theorem}\label{thm:components}
The resonance components of $G$ are indexed by the ideals of $\B_G$, and
\begin{equation}\label{eq:decomposition}
 R(G)\cong\bigsqcup_{J\in\J(\B_G)}\Cov\J(Q_J).
\end{equation}
In particular, the number of connected components is $|\J(\B_G)|$, and $R(G)$ is connected if and only if $\B_G=\varnothing$.
\end{theorem}

\begin{proof}
Fix $J\in\J(\B_G)$. The sets $A_J$ and $Z_J$ are disjoint. Otherwise there would be $b\in\B_G\setminus J$ and $j\in J$ with $b\le j$, contradicting the ideal property of $J$ in the induced order on $\B_G$.

The set $A_J$ is an ideal and $Z_J$ is an upset, so $P_G\setminus Z_J$ is an ideal. Moreover $A_J\cap\B_G=J$: a frozen predecessor of an element of $J$ belongs to $J$ because $J$ is an ideal of the induced frozen order. Thus $A_J$ itself realizes the prescribed frozen coordinates. The ideals $I$ of $P_G$ satisfying $I\cap\B_G=J$ are exactly those in the nonempty interval
\begin{equation}\label{eq:interval}
 A_J\subseteq I\subseteq P_G\setminus Z_J.
\end{equation}
Necessity follows from downward closure. Conversely, $A_J\cap\B_G=J$, and every element of $\B_G\setminus J$ lies in $Z_J$, so \eqref{eq:interval} forces the required intersection.

The maps
\[
 I\longmapsto I\setminus A_J,\qquad
 K\longmapsto A_J\cup K
\]
give inverse order isomorphisms between the ideal interval \eqref{eq:interval} and $\J(Q_J)$. To check the second map, a predecessor in $P_G$ of an element of $Q_J$ cannot belong to $Z_J$, since $Z_J$ is an upset; it therefore lies in $Q_J$ or $A_J$. Thus an ideal of $Q_J$, together with $A_J$, is an ideal of $P_G$.

Every element of $Q_J$ is flippable, because every element of $\B_G$ was removed in \eqref{eq:residual}. By \cref{lem:allowed}, all cover edges in this interval are resonance edges. Its covering graph is connected. On the other hand, no resonance edge changes membership of any element of $\B_G$. Hence these nonempty intervals are precisely the resonance components, giving \eqref{eq:decomposition}. A nonempty finite poset has at least two ideals, which proves the final assertion.
\end{proof}

Connected-component descriptions by heights and frozen data are part of the established theory of planar matching reconfiguration; see Fournier~\cite{Fournier2003}, the tiling setting of Desreux et al.~\cite{Desreux2004}, and Zhang's direct-sum theorem~\cite{Zhang2010}. The form \eqref{eq:residual} records each component as an explicit residual poset obtained from the single shortest-path construction. This is the form needed to compare component types and their multiplicities. All residual orders are induced poset orders: comparisons are retained even when a chain witnessing them in an earlier diagram used an element that has been removed.

Using \eqref{eq:sigma}, define the multiset
\begin{equation}\label{eq:signature}
 \Sig(G)=\{\!\{\sigma(Q_J):J\in\J(\B_G)\}\!\}.
\end{equation}
An empty $Q_J$ contributes one empty inner multiset, corresponding to one isolated matching. If $G$ has no perfect matching, define $\Sig(G)$ to be the empty outer multiset. These two cases are distinct.

\begin{theorem}\label{thm:general}
For connected plane bipartite graphs $G$ and $H$,
\begin{equation}\label{eq:generalcriterion}
 R(G)\cong R(H)\quad\Longleftrightarrow\quad\Sig(G)=\Sig(H).
\end{equation}
The signature is determined by the embedded input graphs and is independent of their reference perfect matchings and black--white colourings.
\end{theorem}

\begin{proof}
Assume first that both graphs have perfect matchings. By \cref{thm:components}, their connected resonance components are exactly the graphs $\Cov\J(Q_J)$. By \cref{lem:rigidity}, two such components are isomorphic exactly when their $\sigma$-values agree. Two finite graphs are isomorphic exactly when their multisets of connected-component isomorphism types agree. This proves \eqref{eq:generalcriterion}. The convention for the empty resonance graph covers graphs without perfect matchings. Independence of the choices follows from \cref{prop:choices} below.
\end{proof}

\begin{corollary}\label{cor:componentmetric}
If perfect matchings $M,N$ belong to the same resonance component, and $h,h'$ are their heights relative to the same reference matching, then
\[
 \dist_{R(G)}(M,N)=\sum_{f\in\F}|h_f-h'_f|.
\]
For the component indexed by $J$, its diameter and isometric dimension are both $|Q_J|$.
\end{corollary}

\begin{proof}
Within a component, every changing threshold class is a singleton. The number of differing ideal coordinates is therefore the sum of the face-height differences. Apply \eqref{eq:idealdistance} to $\J(Q_J)$, and argue as in \cref{cor:diameter} for the dimension.
\end{proof}

\section{Choices, computation and examples}\label{sec:examples}

\begin{proposition}\label{prop:choices}
Changing the reference perfect matching gives an isomorphism of the threshold preorders and their quotient posets, preserving flippability. Exchanging black and white gives an order anti-isomorphism with the same property. Both changes preserve \eqref{eq:signature}.
\end{proposition}

\begin{proof}
Let the new reference matching have height $a$ relative to the old one. For each individual dual arc $\alpha:u\to v$, its new cost is
\[
 c'(\alpha)=c(\alpha)+a_u-a_v.
\]
These are again the costs zero and one defined by the new matching. Telescoping along paths gives
\[
 d'(f,g)=d(f,g)+a_f-a_g,
 \qquad \ell'_f=\ell_f-a_f,\qquad u'_f=u_f-a_f.
\]
The map $(f,k)\mapsto(f,k-a_f)$ is therefore an isomorphism in \eqref{eq:order}. It preserves each face label and the sizes of threshold classes, hence flippability.

Exchanging black and white reverses every dual arc, so the new distance is $d'(f,g)=d(g,f)$, with bounds $\ell'_f=-u_f$ and $u'_f=-\ell_f$. The map
\[
 (f,k)\longmapsto(f,1-k)
\]
is an anti-isomorphism between the threshold preorders. The offset follows from the integer equivalence $h_f<k\Longleftrightarrow-h_f\ge1-k$. The map preserves face labels and class sizes, hence flippability. If $\alpha:P_G\to P'_G$ is this anti-isomorphism, then an ideal $I$ corresponds to $P'_G\setminus\alpha(I)$. In particular $J\in\J(\B_G)$ corresponds to $\B'_G\setminus\alpha(J)$. The map $\alpha$ exchanges the forced-in set $A_J$ with the new forced-out set, and $Z_J$ with the new forced-in set. It therefore restricts to an anti-isomorphism between the residual posets. Since $\sigma(Q)=\sigma(Q^{\op})$, the signature is unchanged.
\end{proof}

\subsection{Finite construction}
The construction can be carried out in the following order.
\begin{enumerate}
\item Find one perfect matching, or record that the resonance graph is empty.
\item Read the fixed embedding and build the dual arcs in \eqref{eq:dual}.
\item Compute directed all-pairs shortest paths, the bounds \eqref{eq:bounds}, and the threshold relation \eqref{eq:order}.
\item Form the quotient poset and identify its flippable elements by testing class sizes and facial boundaries.
\item For an elementary graph, compare the resulting connected posets up to duality. In general, enumerate $\J(\B_G)$, form \eqref{eq:residual}, and retain the multiset \eqref{eq:signature}.
\end{enumerate}
Put $n=|V(G)|$, $m=|E(G)|$, and let $T_{\rm PM}(n,m)$ denote the cost of finding one perfect matching or certifying its absence. Reading the embedding and constructing the dual take $O(n+m)$ time. All-pairs shortest paths take $O((q+1)^3)$ time, and the explicit threshold relation has $O(q^4)$ entries by \cref{prop:size}. Computing its strong components forms the quotient; facial boundary tests and the flippability labels take polynomial time as well. Thus the first four steps take
\[
 O\bigl(T_{\rm PM}(n,m)+n+m+(q+1)^4\bigr)
\]
time and polynomial space. These bounds are not intended to be optimal. The last step can have exponentially many component records, and a poset-isomorphism subproblem remains. No assertion of polynomial-time resonance-graph isomorphism is made.

\subsection{The outerplane specialization}
Suppose $G\ne K_2$ is elementary and outerplane. Let $M_-$ and $M_+$ be the matchings represented by $\ell$ and $u$. Their symmetric difference is a union of vertex-disjoint alternating cycles. In an outerplane embedding no vertex lies strictly inside a cycle, so these cycles cannot be nested. The height difference $u_f-\ell_f$ is the signed number of these cycles enclosing $f$, and hence is at most one. It is positive: otherwise $d(o,f)=d(f,o)=0$, contradicting the absence of a zero-weight directed dual cycle in \cref{lem:elementary}. Thus each finite face contributes exactly one threshold.

If the reference matching is changed to $M_-$, these thresholds all have level one. Relation~\eqref{eq:order} then reduces to zero-weight reachability on the finite faces. Such a zero-weight path cannot pass through $o$, because after rebasing $d(o,f)=1$ for every finite face $f$. The height difference between $M_-$ and $M_+$ equals one on every finite face and zero on $o$. Formula~\eqref{eq:matching} then gives $M_-\triangle M_+=\partial o$. In a $2$-connected outerplane graph this outer boundary is a Hamiltonian cycle, so both extreme matchings use only boundary edges. In particular every internal edge has matching indicator zero in $M_-$. The zero-weight orientation of the inner dual is consequently the face orientation determined by the black-to-white primal edges. This identifies the level-one threshold order with the usual inner-face poset, up to a global order reversal if the opposite orientation convention is used. In this case \cref{thm:main} recovers the face-poset form of the outerplane characterization in~\cite[Section~4]{Brezovnik2024}. The height layers are precisely the additional data needed when a finite face can take more than two height values.

\Needspace{8\baselineskip}
\begin{example}\label{ex:grid}
Consider the ordinary plane embedding of the $4\times4$ grid, with $16$ vertices and $9$ finite square faces. There are $36$ perfect matchings. The threshold set has $10$ elements: each of the eight noncentral finite faces contributes one, and the central face contributes two. Thus a construction with only one poset element per finite face would miss one coordinate. The diameter and isometric dimension of its resonance graph are both $10$ by \cref{cor:diameter}.
\end{example}

For a concrete reference in \cref{ex:grid}, draw vertex $(r,c)$ at $(c,-r)$, where $0\le r,c\le3$, colour $r+c$ even black, and match $(r,0)$ to $(r,1)$ and $(r,2)$ to $(r,3)$ in every row. Label each finite square by its upper-left vertex $(r,c)$, with $0\le r,c\le2$. The bounds are listed in \cref{tab:grid}; the supplementary script also outputs all directed distances for this geometric embedding.

\begin{table}[tb]
\centering
\caption{Pairs $(\ell_f,u_f)$ for the nine finite faces of the $4\times4$ grid with the specified horizontal reference matching.}\label{tab:grid}
\begin{tabular}{c@{\qquad}ccc}
\toprule
$r\backslash c$&$0$&$1$&$2$\\
\midrule
$0$&$(0,1)$&$(0,1)$&$(0,1)$\\
$1$&$(-1,0)$&$(-1,1)$&$(-1,0)$\\
$2$&$(0,1)$&$(0,1)$&$(0,1)$\\
\bottomrule
\end{tabular}
\end{table}

\begin{figure}[tb]
\centering
\begin{tikzpicture}[scale=.9]
\begin{scope}
\draw (0,0)--(2,0)--(2,2)--(0,2)--cycle;
\draw (2,2)--(3,2)--(4,2);
\foreach \p in {(0,0),(2,0),(2,2),(0,2),(3,2),(4,2)} \node[vertex] at \p {};
\node[above left] at (2,2) {$a$};\node[above] at (3,2) {$u$};\node[above] at (4,2) {$v$};
\node at (2,-.5) {(a) $R(G)=K_2$};
\end{scope}
\begin{scope}[xshift=7cm]
\draw (0,0)--(2,0)--(2,2)--(0,2)--cycle;
\draw (2,2)--(1.25,1.35)--(.55,.75);
\foreach \p in {(0,0),(2,0),(2,2),(0,2),(1.25,1.35),(.55,.75)} \node[vertex] at \p {};
\node[above right] at (2,2) {$a$};\node[right] at (1.25,1.35) {$u$};\node[left] at (.55,.75) {$v$};
\node at (1,-.5) {(b) $R(G)=2K_1$};
\end{scope}
\end{tikzpicture}
\caption{The same abstract graph with two fixed plane embeddings. The boundary condition makes its single threshold flippable in (a) and frozen in (b).}\label{fig:pendant}
\end{figure}
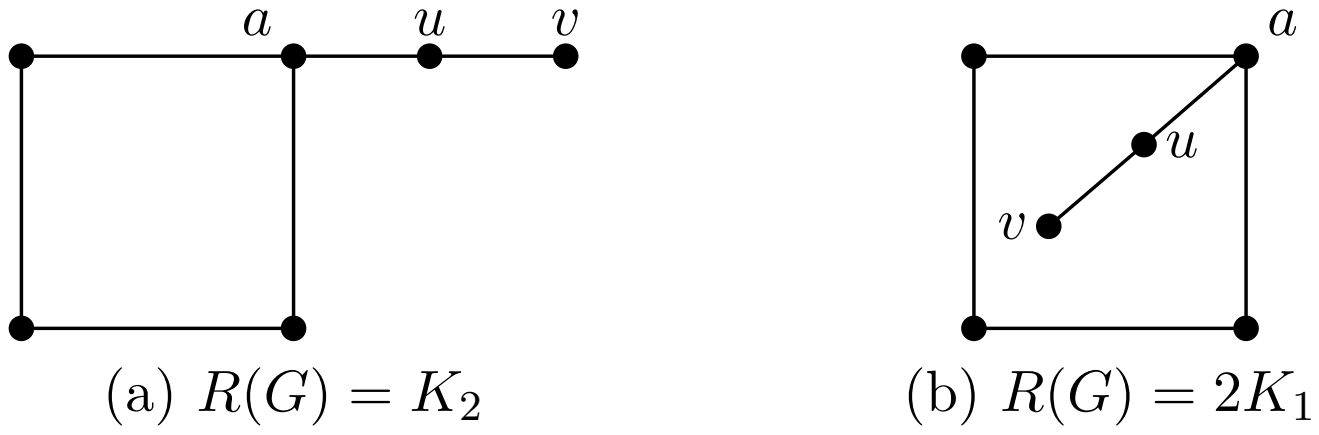

\begin{example}\label{ex:pendant}
Attach the path $a u v$ to a vertex $a$ of a $4$-cycle; the two embeddings are shown in \cref{fig:pendant}. Every perfect matching contains $uv$ and avoids $au$, so there are exactly two perfect matchings. If the path is drawn outside the cycle, the cycle bounds a finite face and $R(G)=K_2$. If it is drawn inside, the only finite facial boundary contains the two bridge edges as well, and it is not a simple cycle. Hence $R(G)=2K_1$. In both embeddings the threshold poset has one element. It is flippable in the first embedding and frozen in the second. This shows why the original facial boundary data cannot be discarded when fixed edges are removed.
\end{example}

\begin{figure}[tb]
\centering
\begin{tikzpicture}[scale=.95]
\coordinate (a) at (0,0);\coordinate (b) at (0,2);
\coordinate (c) at (3,2);\coordinate (d) at (3,0);
\coordinate (x) at (1.5,1);\coordinate (y) at (.8,1.45);
\draw (a)--(b)--(c)--(d)--cycle (a)--(x)--(c);
\draw[line width=1.5pt] (x)--(y);
\foreach \p in {a,b,c,d,x,y}\node[vertex] at (\p) {};
\node[below left] at (a) {$1$};\node[above left] at (b) {$3$};
\node[above right] at (c) {$5$};\node[below right] at (d) {$4$};
\node[below right] at (x) {$2$};\node[above left] at (y) {$0$};
\node at (1,1.82) {$f$};\node at (2.12,.5) {$g$};
\end{tikzpicture}
\caption{A nontrivial threshold quotient. The heavy edge is forced; the two finite-face thresholds are equivalent, and their common quotient label is frozen.}\label{fig:quotient}
\end{figure}
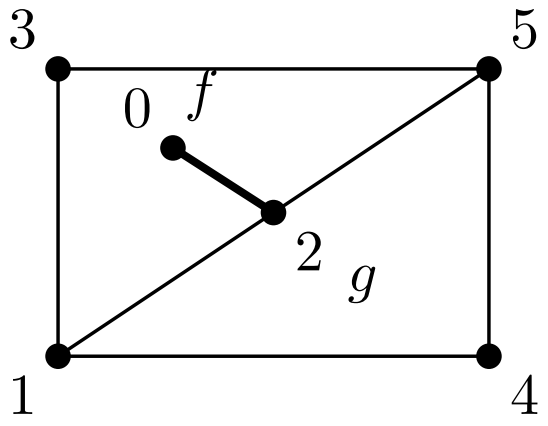

\begin{example}\label{ex:quotient}
As shown in \cref{fig:quotient}, take a $4$-cycle $1\,3\,5\,4\,1$ as the outer boundary, draw the path $1\,2\,5$ inside it, and attach a pendant vertex $0$ to $2$ in the face incident with $3$. The edge set is
\[
 \{02,12,13,14,25,35,45\}.
\]
The edge $02$ belongs to both perfect matchings, so the edges $12$ and $25$ belong to neither. The two finite-face heights must therefore be equal. Each has one threshold after rebasing at the minimum matching, and the two thresholds form a single equivalence class. This quotient element is frozen because the class is not a singleton. The two matchings differ on the outer cycle, which is not a finite facial boundary; consequently $R(G)=2K_1$. This example shows that merely marking nonsimple facial boundaries is insufficient: the threshold quotient must also be retained.
\end{example}

\begin{figure}[tb]
\centering
\begin{tikzpicture}[scale=.88,
    gridvertex/.style={circle,fill=black,inner sep=1.55pt},
    matchingedge/.style={line width=1.5pt}]
\begin{scope}
\draw (0,0)--(3,0)--(3,3)--(0,3)--cycle;
\draw (.8,.8)--(2.2,.8)--(2.2,2.2)--(.8,2.2)--cycle;
\draw[matchingedge] (0,0)--(.8,.8) (3,0)--(2.2,.8)
    (3,3)--(2.2,2.2) (0,3)--(.8,2.2);
\foreach \x/\y in {0/0,3/0,3/3,0/3,.8/.8,2.2/.8,2.2/2.2,.8/2.2}
  \node[gridvertex] at (\x,\y) {};
\node at (1.5,2.64) {$N$};\node at (2.65,1.5) {$E$};
\node at (1.5,.35) {$S$};\node at (.35,1.5) {$W$};
\node at (1.5,1.5) {$C$};
\node[above left] at (0,3) {$u$};\node[above right] at (3,3) {$v$};
\node at (1.5,-.55) {(a) $G$};
\end{scope}
\begin{scope}[xshift=4.15cm]
\draw (0,0)--(3,0)--(3,3)--(0,3)--cycle;
\draw (.8,.8)--(2.2,.8)--(2.2,2.2)--(.8,2.2)--cycle;
\draw[matchingedge] (0,0)--(.8,.8) (3,0)--(2.2,.8)
    (3,3)--(2.2,2.2) (0,3)--(.8,2.2) (1,3)--(2,3);
\foreach \x/\y in {0/0,3/0,3/3,0/3,.8/.8,2.2/.8,2.2/2.2,.8/2.2,1/3,2/3}
  \node[gridvertex] at (\x,\y) {};
\node at (1.5,2.64) {$N$};\node at (2.65,1.5) {$E$};
\node at (1.5,.35) {$S$};\node at (.35,1.5) {$W$};
\node at (1.5,1.5) {$C$};
\node[above left] at (0,3) {$u$};\node[above] at (1,3) {$s$};
\node[above] at (2,3) {$t$};\node[above right] at (3,3) {$v$};
\node at (1.5,-.55) {(b) $H$};
\end{scope}
\begin{scope}[xshift=9.05cm,yshift=.2cm]
\coordinate (cl) at (0,0);
\coordinate (n) at (-.55,.85);\coordinate (s) at (.55,.85);
\coordinate (e) at (-.55,1.7);\coordinate (w) at (.55,1.7);
\coordinate (ch) at (0,2.55);
\draw (cl)--(n)--(e)--(ch)--(w)--(s)--(cl)
  (n)--(w) (s)--(e);
\foreach \p in {cl,n,s,e,w,ch} \node[gridvertex] at (\p) {};
\node[below] at (cl) {$(C,0)$};\node[above] at (ch) {$(C,1)$};
\node[left] at (n) {$(N,0)$};\node[right] at (s) {$(S,0)$};
\node[left] at (e) {$(E,1)$};\node[right] at (w) {$(W,1)$};
\node at (0,-.75) {(c) $P_G=P_H$};
\end{scope}
\end{tikzpicture}
\caption{Two nonouterplanar elementary plane bipartite graphs with the same threshold poset. Heavy edges form the reference matchings. Panel (c) shows the common Hasse diagram; upward edges indicate increasing order.}\label{fig:isomorphic-pair}
\end{figure}
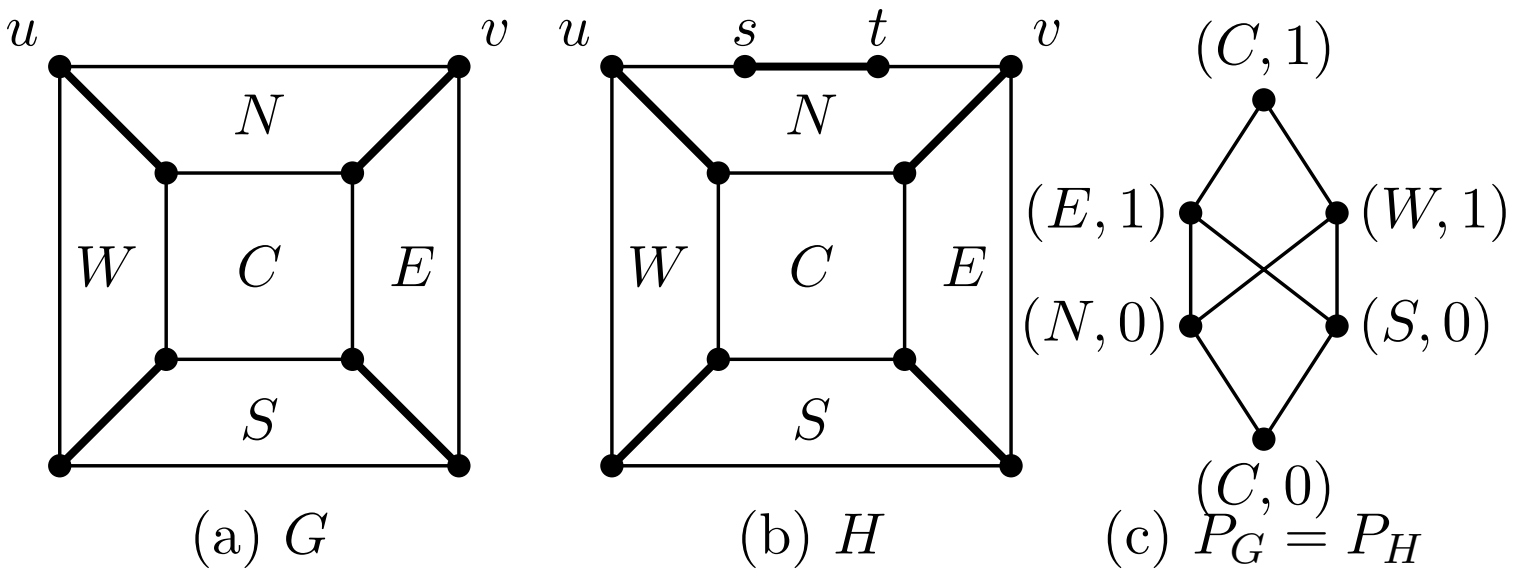

\begin{example}\label{ex:isomorphic-pair}
Let $G$ be the cube graph drawn as two nested $4$-cycles joined at corresponding vertices, as in \cref{fig:isomorphic-pair}(a). Let $H$ be obtained by replacing the upper outer edge $uv$ by a path $ustv$ of length three, drawn along the same edge. These graphs have $8$ and $10$ vertices, respectively, and hence are not isomorphic. Nevertheless, their face-labelled threshold posets are identical.

Here is the common poset explicitly. In $G$, use the four edges joining the two squares as the reference matching $M_0$; the corresponding reference matching in $H$ is $M_0\cup\{st\}$. Colour the upper-left outer vertex black and extend the colouring. Denote the four faces between the squares by $N,E,S,W$, and the central face by $C$. The zero-weight dual arcs run from each of $E,W$ to each of $o,C,N,S$, and from each of $o,C$ to each of $N,S$; their reverse arcs have weight one. Hence the shortest-path bounds are
\[
\begin{array}{c|ccc}
 f&N,S&E,W&C\\ \hline
 \ell_f&-1&0&-1\\
 u_f&0&1&1
\end{array}
\]
and the threshold order is
\begin{equation}\label{eq:cube-poset}
 (C,0)<\{(N,0),(S,0)\}<\{(E,1),(W,1)\}<(C,1).
\end{equation}
Each brace denotes a two-element antichain, and every element of an earlier level is below every element of a later level. In particular, the poset has six elements and nine ideals. Independently, a cube matching uses zero, two or four joining edges; these cases contribute four, four and one matchings, respectively. The associated resonance graph has nine vertices, diameter six and isometric dimension six.

To verify that subdivision preserves the poset, consider any edge $uv$ oriented from black to white, with indicator $m\in\{0,1\}$ in a reference matching. Its two corresponding matchings on the replacement path are forced: if $uv$ belongs to the matching, use $us$ and $tv$; otherwise use $st$. Thus subdivision gives a bijection between perfect matchings. Along the geometric direction $u,s,t,v$, the reference indicators are
\[
 (m,1-m,m).
\]
The middle edge is oriented from $t$ to $s$, so its left and right faces are exchanged. Consequently each of the three new edges contributes exactly the same pair of weighted dual arcs as the original edge. The weighted dual only acquires parallel copies; all directed distances, face bounds and threshold comparisons are unchanged. Under the natural face correspondence, the poset isomorphism in \cref{thm:main} is therefore the identity $(f,k)\mapsto(f,k)$.

Both graphs are elementary. In $G$, each joining edge lies in $M_0$, and each square edge lies in a perfect matching obtained by independently matching the two squares. In $H$, old edges retain this property under the bijection. The two end edges of the subdivided path occur when $uv$ is used, and its middle edge occurs when $uv$ is avoided; both cases occur in $G$. Both graphs are nonouterplanar: $G$ contains a subdivision of $K_{2,3}$ formed by three internally disjoint length-three paths between opposite cube vertices, and suppressing the two new degree-two vertices of $H$ recovers $G$. Thus this example applies the criterion to two distinct graphs beyond the outerplane class. The subdivision itself is used only as a transparent illustration of the invariant.
\end{example}

\subsection{Independent checks}
The examples were checked by directly enumerating perfect matchings and forming facial symmetric differences independently of the poset construction. The baseline corpus comprises the eleven connected planar bipartite graphs in the NetworkX graph atlas through seven vertices that admit a perfect matching, nine grids of sizes $2\times2$, $2\times3$, $2\times4$, $2\times5$, $3\times4$, $3\times6$, $4\times4$, $4\times5$ and $4\times6$, and four named entries: two squares joined by a bridge, a square with a pendant path of length two, the cube and the circular ladder on eight vertices. Repeated isomorphism classes are retained; in particular the last two entries are isomorphic.

For each entry we use one embedding returned by the planarity routine and designate every face in turn as unbounded. We do not enumerate all embeddings of each abstract graph. The supplied manifest fixes the graph edges, rotation system, facial walks, reference matching and colour classes, and supports exact replay independently of later choices made by the planarity routine. The saved baseline was run with Python~3.12.14 and NetworkX~3.7. Separate geometric checks provide the grid bounds in \cref{tab:grid} and the cube-pair data in \cref{ex:isomorphic-pair}; these do not change the baseline totals.

There were $24$ input entries and $110$ choices of unbounded face. Across these choices, the directly constructed graphs contained $6\,865$ matching vertices and $16\,995$ resonance edges. The checks verified the height--ideal bijection, the retained-edge rule in \cref{lem:allowed}, the decomposition in \cref{thm:components}, and the elementary singleton and connectedness assertions. The sample included five disconnected resonance graphs and a nontrivial threshold quotient. These computations are consistency checks; no finiteness argument in the proofs depends on this sample.

\section{Scope of the characterization}\label{sec:scope}

The elementary criterion applies classical matching-lattice, potential-poset and covering-graph results. The explicit correspondence in \cref{prop:knauer} shows that \eqref{eq:order} is a shortest-path presentation of the existing potential poset, valid from an arbitrary reference matching after translation. In the general case, the construction keeps the original facial boundaries, distinguishes forbidden cover labels, and records each component through \eqref{eq:residual}. Together with their multiplicities, these data give the complete invariant in \cref{thm:general} for the connected version of Problem~2 in~\cite{Brezovnik2024}.

The fixed plane embedding is essential. In particular, changing the unbounded face is not one of the choice changes covered by \cref{prop:choices}. A mirror image of the entire embedding reverses the height convention and therefore only dualizes the poset, but designating a different face as unbounded can change which cycles are available for resonance flips, as \cref{ex:pendant} illustrates.

For disconnected embedded graphs, the construction extends under the convention that a move is allowed only when the \emph{entire boundary} of one finite face is a single simple cycle. The bounded-face circulations remain an integral basis of rank $|E|-|V|+c$, where $c$ is the number of connected components. The height, threshold and residual-interval arguments then apply unchanged. The choice of bipartition can be fixed independently on the connected components; the resulting signature is invariant because it still describes the resonance graph by \cref{lem:allowed,thm:components,lem:rigidity}. The single global anti-isomorphism in \cref{prop:choices} is asserted only for the connected setting.

This extension excludes both flipping just one boundary component of a multiply connected face and flipping several boundary components simultaneously. For example, two disjoint nested $4$-cycles give $2K_2$ under the entire-boundary convention: only the inner disk face can flip. Allowing either individual boundary component of the annular face to flip instead gives $C_4$. These are different definitions of adjacency. We therefore keep connectedness in the main theorems rather than conflate these conventions.

The signature need not be a compact list in the non-elementary case, because the number of resonance components can be large. It remains useful to seek shorter descriptions of repeated residual-poset types and to determine when the shortest-path criterion can be replaced by local transformations of the original embedded graph. Those are further structural and algorithmic questions, separate from the equivalence proved here.

\paragraph{Funding.}
This work was supported by the National Natural Science Foundation of China (Grant No.~12671419, 12201471) and the Natural Science Foundation of Shandong Province (Grant No.~ZR2024MA073).

\paragraph{Data availability.}
No datasets were generated or analysed during the current study.

\paragraph{Use of generative AI.}
ChatGPT was used for mathematical exploration, literature discovery and assistance with drafting. The author is responsible for the submitted content.

\end{document}